\documentclass{amsart}
\usepackage{amsmath, amssymb, 
graphicx, mathrsfs, enumerate}
\usepackage[all]{xy}
\usepackage{xcolor}
\usepackage{comment}
\usepackage{latexsym}
\usepackage{booktabs,array,longtable,tabularx}
\usepackage{hyperref}

\newtheorem{prop}{Proposition}[section]
\newtheorem{lemma}[prop]{Lemma}
\newtheorem{corollary}[prop]{Corollary}
\newtheorem{theorem}[prop]{Theorem}

\newtheorem{remark}[prop]{Remark}

    \def\PSL{{\rm PSL}}
        \def\PGL{{\rm PGL}}
        \def\PSU{{\rm PSU}}
        \def\Sz{{\rm Sz}}
        \def\SL{{\rm SL}}
        \def\SU{{\rm SU}}

        \def\GL{{\rm GL}}
        \def\GU{{\rm GU}}
        \def\PGU{{\rm PGU}}
        
        \def\PP{\mathcal{P}}
        \def\FF{\mathcal{F}}
        \def\MM{\mathcal{M}}
        \def\E{\mathcal{E}}
        
        \def\Cen{\mathrm{C}}
        \def\eps{\varepsilon}
\newcommand{\set}[1]{\left\{#1\right\}}               %  insieme
\newcommand{\seq}[1]{\left<#1\right>}                 %  sottogr generato     

\newcommand{\coloneq}{\mathrel{\mathop:}=}

\begin{document}
\title[Enhanced power graphs]{$C_4$-freeness of enhanced power graphs of finite groups}

\author{Daniela Bubboloni} 
 \address{Dipartimento di Matematica  e
      Informatica 'Ulisse Dini', 
		Viale Morgagni 67/A, 50134 Firenze, 
      Italy}
 \email{daniela.bubboloni@unifi.it}

\author{Francesco Fumagalli} 
 \address{Dipartimento di Matematica  e
      Informatica 'Ulisse Dini', 
		Viale Morgagni 67/A, 50134 Firenze, 
      Italy}
	\email{francesco.fumagalli@unifi.it}
	
\author{Cheryl E. Praeger}
 \address{Centre for the Mathematics of Symmetry and Computation, University of Western Australia, Perth 6009, Australia}
 \email{Cheryl.Praeger@uwa.edu.au}

\thanks{The first two authors are partially supported by the Italian INdAM-GNSAGA. The third author acknowledges the hospitality of DIMAI and financial support from GNSAGA which led to this  fruitful collaboration.
This work is also funded by the national project PRIN 2022- 2022PSTWLB - Group Theory and Applications - CUP B53D23009410006. 
}

\begin{abstract} 
The enhanced power graph, 
$\mathcal{E}(G)$, of a group 
$G$ has vertex set $G$ 
and two elements are adjacent 
if they generate a cyclic 
subgroup. We  characterise the 
finite nonabelian simple groups $G$ whose 
enhanced power graph is 
$C_4$-free, namely it has no 
induced $4$-cycles.

\end{abstract}
\maketitle

\section{Introduction}\label{sec:intro}

Let $G$ be a finite group. The \emph{enhanced power graph} $\E(G)$ of $G$ is the graph with vertex set $G$ in which two distinct elements $x,y$ are adjacent if and only if $\langle x,y\rangle$ is cyclic. It contains  the \emph{power graph} of $G$ (where $x,y$ are adjacent when one is a power of the other) as a spanning subgraph, and $\E(G)$ is a refinement of the commuting graph, since two elements generating a cyclic subgroup commute. Enhanced power graphs were introduced in~\cite{Aalipour} as a way to measure how far the cyclic structure of a group is from being captured by the power graph, and their graph-theoretic properties have been studied extensively ever since. A recurring theme is to ask which group-theoretic properties are encoded by prescribed graph-theoretic properties of $\E(G)$, such as connectivity, perfectness, or the absence of certain induced subgraphs.

Two properties are of particular interest here. A graph is a \emph{cograph} if it has no induced path on four vertices, and it is \emph{chordal} if it has no induced cycle of length at least four. In~\cite{BFP} we study  the finite groups $G$ whose enhanced power graph is a cograph. Among other results, we prove  that in this case $\E(G)$ is automatically chordal and in particular has no induced $4$-cycle~\cite[Theorem~A]{BFP}. We also classify  the finite nonabelian simple groups $G$ for which $\E(G)$ is a cograph~\cite[Theorem~B]{BFP}: these are exactly the groups in the list
\begin{equation}\label{e:L1}
\mathcal{L}_1=\{\PSL_2(q),\ \PSL_3(4),\ \Sz(q)\},    
\end{equation}
where $q\ge4$ for $\PSL_2(q)$ and $q=2^{2m+1}\ge8$ for $\Sz(q)$. 

Being a cograph, or being chordal, are strong conditions on a graph, and it is natural to ask which additional finite simple groups satisfy the weaker requirement \emph{that $\E(G)$ has no induced $4$-cycle, that is, that $\E(G)$ is $C_4$-free}. By~\cite[Theorem~B]{BFP} the class of simple groups with $C_4$-free enhanced power graph contains all the groups in the list $\mathcal{L}_1$ above together with three additional groups $A_7, M_{11}$ and $J_1$,  but~\cite[Theorem~B]{BFP} falls short of a complete determination. Our main result Theorem~\ref{t:main} below explicitly determines  which finite nonabelian simple groups have a $C_4$-free enhanced power graph.

To state the result we fix some notation. We write $\FF$ for the set of Fermat primes (primes of the form $2^t+1$, $t\geq1$) and $\MM$ for the set of Mersenne primes (primes of the form $2^t-1$, $t\geq2$). We also set
\[
3\FF=\{\,3\cdot2^s+1 \;:\; s\ge1,\ 3\cdot2^s+1\ \text{prime}\,\},\quad
3\MM=\{\,3\cdot2^s-1 \;:\; s\ge1,\ 3\cdot2^s-1\ \text{prime}\,\}.
\]
For instance $\FF=\{3,5,17,257,65537\}$ up to the known Fermat primes, $3\FF=\{7,13,97,193,\dots\}$, $\MM=\{3,7,31,127,\dots\}$ and $3\MM=\{5,11,23,47,191,\dots\}$. 

\begin{theorem}\label{t:main}
Let $G$ be a finite nonabelian simple group. Then $\E(G)$ is $C_4$-free if and only if either $\E(G)$ is a cograph, that is $G$ lies in the class $\mathcal{L}_1$, or $G$ is one of the following groups:
\begin{itemize}
\item $\PSL_3(q)$ with $q\in \FF\cup3\FF$,
\item $\PSU_3(q)$ with $q\in \MM\cup3\MM$,
\item $A_7$, ${}^2F_4(2)'$, $M_{11}$ and $J_1$.
\end{itemize}
\end{theorem}

By~\cite[Theorem~B]{BFP}, for none of the groups listed in Theorem \ref{t:main} is the enhanced power graph a cograph. Hence Theorem~\ref{t:main} exhibits exactly which nonabelian simple groups have an enhanced power graph that is $C_4$-free but is not a cograph. Note that the answer is arithmetic in nature: the families $\PSL_3(q)$ and $\PSU_3(q)$ appear only when $q$ is a prime of one of the four special forms above, so the list is infinite if and only if there are infinitely many primes of one of these four forms, and it is not known whether any of the four sets $\FF$, $\MM$, $3\FF$, $3\MM$ is infinite (see, e.g., \cite[A3]{Guy2004}).

\medskip
\noindent\textbf{Strategy of the proof.}
The proof combines three ingredients. The first is a necessary and sufficient condition, given  in~\cite[Proposition 4.14]{BFP}, for the existence of an induced $4$-cycle in $\E(G)$: this happens if and only if $G$ contains a subgroup $AB$ where $A=\langle a_1,a_2\rangle$ and $B=\langle b_1,b_2\rangle$ are non-cyclic, $A$ and $B$ centralise each other, and the orders of the $a_i$ and $b_j$ are prime powers with $\gcd(|a_i|,|b_j|)=1$ (Proposition~\ref{p:AB}). The second is that, for a nonabelian simple group $G$, this property holds in $G$ if and only if it holds in some maximal subgroup of $G$ (see Corollary~\ref{c:C_4_on_maximal}). The third is the classification of finite simple groups together with~\cite[Theorem~B]{BFP}, which reduces the problem to examining the simple groups $\PSL_3(q)$, $\PSU_3(q)$, the Ree groups ${}^2G_2(q)$ and the Tits group ${}^2F_4(2)'$.

For $\PSL_3(q)$ and $\PSU_3(q)$ we first show that an induced $4$-cycle exists unless $q$ is a prime and $(q-\varepsilon)/\gcd(3,q-\varepsilon)$ is a power of $2$ (where $\varepsilon=\pm1$ according to the linear or unitary case). The latter condition is made explicit using Mih\u{a}ilescu's theorem (Catalan's conjecture), and it is exactly the condition $q\in \FF\cup3\FF$ for $\PSL_3(q)$ and $q\in \MM\cup3\MM$ for $\PSU_3(q)$. For these primes we then examine the maximal subgroups one by one. The most delicate cases are the point stabilisers and the stabilisers of non-degenerate points, which are handled through the quotients $\tfrac1d\mathrm{GL}^{\varepsilon}_2(q)$, where $d=\gcd(3,q-\varepsilon)$, whose enhanced power graphs we analyse in detail; the Borel subgroups of $\PSU_3(q)$ require a separate argument. For the Ree groups we exhibit an explicit induced $4$-cycle, and for the Tits group we use the information in the \textsc{Atlas} about centralisers of  elements of prime-power order.

\medskip
\noindent\textbf{Organisation of the paper.}
In Section~2 we collect the results from~\cite{BFP} that we use. Section~3 treats the linear and unitary groups and contains the technical core of the paper, including the analysis of $\mathrm{GL}^{\varepsilon}_2(q)$ and its central quotients (Proposition~3.3) and the proof for $\PSL_3(q)$ and $\PSU_3(q)$ (Proposition~3.5). Section~4 deals with the Ree groups and the Tits group. The proof of Theorem~\ref{t:main} is completed in Section~5.

\section{Preliminary results}
\label{sec:preliminars}
In the first part of this section we collect some results from~\cite{BFP} that we use repeatedly in the next sections. For the reader's convenience we prefer to give concise and practical versions of these results. For more detailed statements and implications, as well as for their proofs, we refer the reader to~\cite{BFP}.
We also introduce new results with respect to \cite{BFP}: Corollary~\ref{c:AB} and the last two lemmas of this section  (Lemma~\ref{l:central} and Lemma~\ref{l:borel}). 
\begin{lemma}[Monotonicity]
\label{l:mono}
If $H\le G$ then $\E(H)$ is an induced subgraph of $\E(G)$. In particular if $\E(G)$ is  $C_4$-free (respectively, a cograph), so is $\E(H)$.
\end{lemma}

\begin{proof}
Adjacency in $\E(\cdot)$ is defined by $\langle x,y\rangle$ being cyclic, which does not depend on the ambient group. See also \cite[Corollary 3.3]{BFP}. 
\end{proof}

\begin{theorem}\cite[Theorem A]{BFP}
\label{t:ThmA}
Let $G$ be a finite group such that $\mathcal{E}(G)$  is a cograph. Then $\mathcal{E}(G)$  is chordal and therefore it is $C_4$-free.
\end{theorem}
\begin{prop}\label{p:W}
\cite[Proposition 4.3]{BFP} For a group $G$, the following are equivalent.
\begin{enumerate}
    \item[$(a)$]  $\mathcal{E}(G)$ is a cograph;
    \item[$(b)$] %either $G$ is cyclic, or $G$ is non-cyclic and,
    for all pairwise distinct maximal cyclic subgroups $A, B, C$ of $G$,  either $A\cap B\leq A\cap C$ or 
$A\cap C\leq A\cap B$.    
\end{enumerate}
\end{prop}
\begin{corollary}\label{c:simil_Ma} 
\cite[Corollary 4.5]{BFP}
Let $G$ be a non-cyclic  group and let $p$ be a prime. 
Suppose that, for all distinct maximal cyclic subgroups $H$ and $K$ of $G$, there exists $a\geq0$ such that 
$|H\cap K|=p^a$. 
Then  $\mathcal{E}(G)$ is a cograph.
\end{corollary}

\begin{prop}\label{p:AB}\cite[Proposition 4.14]{BFP}
Let $G$ be a finite group. Then the following are equivalent.
\begin{enumerate}
    \item[$(a)$]  $\mathcal{E}(G)$ has an 
induced $4$-cycle;
    \item[$(b)$] $G$ has a subgroup $H$ of the form $H=AB$, where $A,B\leq G$ satisfy the following conditions:
    \begin{enumerate}
        \item[$(i)$] $A=\seq{a_1,a_2}$ and $B=\seq{b_1,b_2}$ are both non-cyclic;
        \item[$(ii)$] $A$ and $B$ centralise each other;
        \item[$(iii)$] for $i,j\in[2]$, $|a_i|$ and $|b_j|$ are prime powers, and $\gcd(|a_i|,|b_j|)=1$.
    \end{enumerate}
\end{enumerate}
\end{prop}

\begin{corollary}
\label{c:AB}
Let $G$ be a finite group. If $\E(G)$ has an induced $4$-cycle, then there are commuting non-cyclic subgroups $A=\langle a_1,a_2\rangle$ and $B=\langle b_1,b_2\rangle$ with all $a_i,b_j$ of prime power order, and $\gcd(|a_i|,|b_j|)=1$. Moreover, for every $i,j\in [2]$,
\[
\Cen_G(a_i)\ge B,\qquad \Cen_G(b_j)\ge A,
\]
so $\Cen_G(a_i)$ and $\Cen_G(b_j)$ are non-cyclic. Consequently at least two distinct primes $r$ and $s$ occur for which some $r$-element and some $s$-element have non-cyclic centralisers, and if $\ell$ denotes a prime with $\ell\mid|a_1|$, then $\ell\nmid|b_j|$ for all $j\in [2]$.
\end{corollary}

\begin{proof}
The first part of the statement is a direct consequence of the implication $(a)\implies (b)$ of  Proposition~\ref{p:AB}. For the second assertion,
since $[A,B]=1$ we have $B\le\Cen_G(a_i)$ and $A\le\Cen_G(b_j)$; as $A,B$ are non-cyclic, so are these centralisers. The elements $a_1,b_1$ are nontrivial of prime power order, say an $r$-element and an $s$-element; as $\gcd(|a_1|,|b_1|)=1$ we get $r\ne s$, so there are two distinct primes $r,s$ for which some $r$- (resp.\ $s$-)element has non-cyclic centraliser. The last assertion is condition (iii) of Proposition~\ref{p:AB}(b).
\end{proof}
\begin{corollary}\cite[Corollary 4.15]{BFP}\label{c:C_4_on_maximal} If $G$ is a finite nonabelian simple group, then $\mathcal{E}(G)$ is $C_4$-free if
and only if, for every maximal subgroup $M$ of $G$, $\mathcal{E}(M)$ is $C_4$-free.
\end{corollary}

\begin{corollary}\label{c:AB_application}\cite[Corollary 4.16]{BFP}
    Suppose that a  group $G$ has a subgroup $H$, with $H$ one of the following groups:
    \begin{enumerate}
        \item[$(a)$]  $C_r^2\times C_s^2$, for $r,s$ distinct primes;
        \item[$(b)$]  $A_4\times S_3$ or $A_4\times C_2^2$;
        \item[$(c)$]  $\SL_2(p)\times \SL_2(p)$ for an odd prime $p$, or $\SL_2(3)\times Q_8$;
        \item[$(d)$]  $\SL_2(p)\circ \SL_2(p)$ for an odd prime $p$, or $\SL_2(3)\circ Q_8$.
        \item[$(e)$]  $\PSL_2(q)\times \PSL_2(q)=\SL_2(q)\times\SL_2(q)$ for  $q=2^f\geq4$.
\end{enumerate}
Then $\mathcal{E}(G)$ is not $C_4$-free.
\end{corollary}
\begin{theorem}\label{p:partition}\cite[Theorem 5.3]{BFP} Let $G$ be a  group. Then the following are equivalent.
\begin{itemize}
    \item [$(i)$] $G$ is cyclic or 
admits a nontrivial partition consisting of cyclic subgroups;
    \item [$(ii)$]  $\mathcal{E}(G)$ is a block graph and a cograph in which 
any two maximal cliques meet in the identity 
element of $G$.
\end{itemize}
\end{theorem}
A good starting point to prove Theorem~\ref{t:main} is ~\cite[Theorem B]{BFP}, in which all finite nonabelian simple groups with  enhanced power graph that is a cograph have been classified. As stated in the introduction, these are precisely the groups appearing in the list 
$$
\mathcal{L}_1=\{ \PSL_2(q),\PSL_3(4), {\rm Sz}(q)\},
$$ 
where $q\geq4$ for $\PSL_2(q)$ and $q=2^{2m+1}\geq 8$ for ${\rm Sz}(q)$.
Moreover, that theorem also furnishes restrictions on  the class $\mathcal{S}$ of finite nonabelian simple groups whose enhanced power graph is $C_4$-free. Indeed, it is proved that  
\begin{equation}\label{eq:class_S}
\mathcal{L}_1\! \cup\! \set{A_7, M_{11}, J_1}\subseteq \mathcal{S} \subseteq \mathcal{L}_1\!\cup\!\set{A_7,
M_{11},  J_1, \PSL_3(q), \PSU_3(q),  {\rm Ree}(q),  {}^2F_4(2)' }
\end{equation}
where $q$ is an odd prime  and $(q-1)/\gcd(3,q-1)$ is a prime power for $\PSL_3(q)$,  $q>2$ for $\PSU_3(q)$, and $q=3^{2m+1}>3$ for ${\rm Ree}(q)$.

\begin{lemma}[EPPO groups]
\label{l:eppo}
If every element of $G$ has prime power order, then $\E(G)$ is a cograph.
\end{lemma}
\begin{proof}
Every maximal cyclic subgroup is a $p$-group for some $p$. For maximal cyclic $A,B,C$, the subgroups $A\cap B$ and $A\cap C$ are subgroups of the cyclic $p$-group $A$, hence comparable. Apply Proposition~\ref{p:W}.
\end{proof}

\begin{lemma}[Central quotients]\label{l:central}
Let $N\le Z(G)$ with $N\cap G'=1$, and $\overline G=G/N$. Then
\begin{enumerate}
\item[(i)] $\Cen_{\overline{G}}(\overline{g})=\Cen_G(g)N/N$ for every $g\in G$;
\item[(ii)] $Z(\overline{G})=Z(G)/N$;
\item[(iii)] the abelian subgroups of $\overline{G}$ are exactly the images of abelian subgroups of $G$. In particular, the maximal abelian subgroups of $\overline{G}$ are the images of those of $G$.
\end{enumerate}
\end{lemma}
\begin{proof}
$(i)$ $\overline{h}\in \overline{G}$ commutes with $\overline{g}\in \overline{G}$ if and only if $[h,g]\in N$.  Since $[h,g]\in G'$ and $N\cap G'=1$, this holds if and only if $[h,g]=1$. $(ii)$ This follows immediately from $(i)$. $(iii)$ If $\overline{A}\le\overline{G}$ is abelian with preimage $A\ge N$, then $[A,A]\le N\cap G'=1$.
\end{proof}

\begin{lemma}[Borel-type subgroups]\label{l:borel}
Let $G=U\rtimes T$ be finite, with $p$ a prime, $U$ a normal $p$-subgroup with $|Z(U)|=p$, and $T$ a cyclic $p'$-group. Assume that $\Cen_U(t)\in\{1,Z(U)\}$ for every $1\ne t\in T$. Then $\E(G)$ is $C_4$-free.
\end{lemma}

\begin{proof}
Suppose, by contradiction, that $G$ has subgroups $A,B$ as in Proposition~\ref{p:AB}(b). Then since $\gcd(|a_i|,|b_j|)=1$, after interchanging $A$ and $B$ if necessary, we may assume that $A$ contains a nontrivial $p'$-element $a$. Up to replacing $(A,B)$ by a conjugate we can assume that $a\in T$ (as $T$ is a Hall $p'$-subgroup of  $G$, every $p'$-element is conjugate to some element of $T$). Note $\Cen_G(t)=\Cen_U(t)T$ for every $t\in T$. Since $B\le\Cen_G(a)$ is non-cyclic, $\Cen_U(a)\ne1$, so $\Cen_G(a)=Z(U)T$ and $B\le Z(U)T$. Observe that since $Z(U)$ is characteristic in $U$ and $U$ is normal in $G$, then $Z(U)$ is normal in $G$. If $B\cap Z(U)=1$ then $B\cong BZ(U)/Z(U)\le Z(U)T/Z(U)\cong T$ would be cyclic. Since $|Z(U)|=p$, we deduce that  $Z(U)\le B$, and since $B$ is non-cyclic, we have  $B=Z(U)(B\cap T)$ with $B\cap T\ne1$. Take $1\ne t\in B\cap T$. Since $t\in B$, with $B$ centralising $A$, we deduce that $A\le\Cen_G(t)$. Recalling that $A$ is non-cyclic, $\Cen_G(t)$ is   non-cyclic too. Thus  $\Cen_G(t)=Z(U)T$ and $A\le Z(U)T$. Also $A$ centralises $Z(U)\le B$. Therefore
\[
A\le\Cen_{Z(U)T}(Z(U))=Z(U)\times\Cen_T(Z(U)),
\]
a direct product of cyclic groups of coprime orders, hence cyclic. Thus $A$ is cyclic, which is a contradiction.
\end{proof}

%
%      SECTION 3
%
%
%

\section{Linear and Unitary groups} 
\label{sec:linear_unitary}

\subsection{Number Theory Preliminaries}
\label{subsec:number_theory}

We recall some notation stated in the Introduction. Let $\mathcal{F}$ be the set of Fermat primes, that is the prime numbers $p$ of the form $p=2^t+1$. Recall that if $2^t+1$ is a Fermat prime then  $t$ is necessarily a power of $2$. 
Let  $\mathcal{M}$ be the set of Mersenne primes, that is the prime numbers $p$ of the form $p=2^t-1$. Recall that if $2^t-1$ is a Mersenne prime, then $t$ is necessarily a prime. We also set  
\begin{equation}\label{e:3f}
3\mathcal{F} = \set{3\cdot 2^s+1\ \vert \ 3\cdot 2^s+1 \textrm{ is a prime for some $s\geq 1$}}
\end{equation}
and 
\begin{equation}\label{e:3m}
3\mathcal{M} = 
\set{3\cdot 2^s-1\ \vert \ 3\cdot 2^s-1 \textrm{ is a prime for some $s\geq 1$}}.
\end{equation}
We recall the celebrated  result of 
Mih\u{a}ilescu \cite{Miha}, known as Catalan's conjecture.

\begin{theorem}(\cite{Miha})\label{t:Catalan}
For  positive integers $x, y, a, b$ all greater than $1$,
the Diophantine equation
$$
x^{a}-y^{b}=1
$$
has a unique solution, namely,
$(x,a,y,b)=(3,2,2,3)$.
\end{theorem}
We will make several uses of the following immediate consequence of Theorem~\ref{t:Catalan}.

\begin{corollary}\label{c:Catalan}
If $p$ and $r$ are  distinct primes and $a$ and $b$ are positive integers, then 
$$p^a-r^b=1$$
if and only if one of the following holds:
\begin{enumerate}
\item $(p,a,r,b)=(3,2,2,3)$,  
\item $a=1$, $r=2$ and $p=2^b+1$ so $p\in \mathcal{F}$;
\item $b=1$, $p=2$ and $r=2^a-1$ so $r\in \mathcal{M}$.
\end{enumerate}     
\end{corollary}

In the following we will treat the special linear and unitary groups together. In order to do so we adopt the notation of~\cite{GLS3}. 
For $\eps\in\{1,-1\},$  we set $\GL_n^\eps(q)$ to be $\GL_n(q)$ when $\eps=1$ and $\GU_n(q)$ when $\eps=-1$. We use a similar notation for $\SL_n^\eps(q)$
and $\PSL_n^\eps(q)$. In superscripts, we abbreviate \(+1\) and \(-1\) to \(+\) and \(-\), respectively; elsewhere, \(\varepsilon\) is interpreted as a number. 
Treating with those groups, we also set $d=\gcd(n,q-\eps).$ Finally we extend the notation to the sets of prime numbers  introduced above, see \eqref{e:3f} and \eqref{e:3m}, so that we set 
\begin{equation}\label{e:p+-}
\mbox{$\mathcal{P}^+\coloneq \mathcal{F}$,\quad  $\mathcal{P}^-\coloneq \mathcal{M}$,\quad  $3\mathcal{P}^+\coloneq 3\mathcal{F}$\quad  and\quad  $3\mathcal{P}^-\coloneq 3\mathcal{M}$.}    
\end{equation}

\noindent

\subsection{The groups $\GL_2^\eps(q)$ and $\tfrac13\GL_2^\eps(p)$.} 
\label{subsec:GL_GU}
In the following Proposition and till the end of this section 
we  adopt the following notation. A square bracket matrix means the 
image of a matrix inside a projective quotient.

\begin{prop}\label{p:GL(2,q)}
Let $G=\GL_2^\eps(q)$, with $q\geq 2$ a prime power. Then the following hold.
 \begin{enumerate} 
\item $\E(\GL_2^\eps(2))$ is a cograph. 
\item For $q\geq 3$, the following are equivalent:
\begin{enumerate}
\item $\E(\GL_2^\eps(q))$ is a cograph;
\item $\E(\GL_2^\eps(q))$
  is $C_4$-free; 
\item $q-\eps$ is a prime power;
\item when $\eps=1$: either $q=9$, or $q=2^f$ with $q-1\in\mathcal{M}$, or $q\in\mathcal{F}$; 
and when $\eps=-1$: either $q=8$, or $q=2^f$ with $q+1\in\mathcal{F}$, or $q\in\mathcal{M}$.
\end{enumerate}
    \item When $q=p\in 3\mathcal{P}^\eps$, so that $3\mid p-\epsilon$, let $N$ be the central subgroup of $G$ of order $3$ and set  $\tfrac13\GL_2^\eps(p)=G/N$. Then $\mathcal{E}\big(\tfrac13\GL_2^\eps(p)\big)$ is $C_4$-free but is not a cograph. 
\end{enumerate}     
\end{prop}
\begin{proof}
(1) If $q=2$, then $\GL_2(2)\simeq S_3$ and $\GU_2(2)\simeq S_3\times C_3$, and an easy direct computation checks that both have enhanced power graph that is a cograph.

(2)  Let $G=\GL_2^\eps(q)$ with $q\geq 3$.\\  
The implication  $(a) \Rightarrow (b)$ is by   Theorem~\ref{t:ThmA}. 
The implication  $(b) \Rightarrow (c)$ is a consequence of the fact that the group $G$ has  subgroups isomorphic to $C_{q-\eps}\times C_{q-\eps}$, which are  nontrivial since $q\ge 3$, and hence are non-cyclic. Thus if  $q-\eps$ is not a  prime power then, by Corollary~\ref{c:AB_application} (a), $\mathcal{E}(G)$ is not $C_4$-free. 
The implications $(c)\Leftrightarrow (d)$ follow, using Corollary~\ref{c:Catalan} to list the possibilities for  $q$ for which $(c)$ holds.   It remains to prove that $(d) \Rightarrow (a)$ and we do this  case by case. Note that $(d)$ is satisfied precisely when: either 
$G\in\set{\GL_2(9),\GU_2(8)}$, or  $q=2^f$ and $q-\eps\in\mathcal{P}^{-\eps}$, or  $q\in\mathcal{P}^\eps$, with $\mathcal{P}^\eps$ as in \eqref{e:p+-}. 

\smallskip\noindent
{\it Cases: $\GL_2(9)$ and $\GU_2(8)$.}\\
First let $G=\GL_2(9)$. Then $|G|=5760=2^7\cdot 3^2\cdot 5$ and $Z:=Z(G)$ is cyclic of order $8$.
The maximal cyclic subgroups of $G$ are:
\begin{enumerate}
\item[(i)] the cyclic $2$-subgroups of the split tori $C_8\times C_8$ which are maximal cyclic in $G$ (none of them contains $Z$ properly);
\item[(ii)] $Z\times\langle u\rangle\cong C_{24}$, one for each of the four subgroups $\langle u\rangle\le P\cong C_3^2$, for some Sylow $3$-subgroup $P$ of $G$;
\item[(iii)] the non-split tori isomorphic to $C_{80}$.
\end{enumerate}
We observe as follows that any two maximal cyclic subgroups intersect in a $2$-group. Two distinct subgroups of type (ii) meet in $Z$ (as $\langle u\rangle\neq\langle u'\rangle$); two distinct tori of type (iii) meet in $Z$ (a non-scalar element of $C_{80}$ has centraliser exactly that torus); $|C_{24}\cap C_{80}|$ divides $\gcd(24,80)=8$; and anything meeting a $2$-group does so in a $2$-group. Hence every intersection has $2$-power order, and Corollary~\ref{c:simil_Ma} with $p=2$ gives the cograph property for $\mathcal{E}(G)$.

Now let $G=\GU_2(8)$. Then 
$G=H\times Z$ where $Z=Z(G)$ is cyclic of order $9$ and $H\simeq \SU_2(8)\simeq \SL_2(8)$.
We claim that the intersection of two distinct maximal cyclic subgroups of $G$ is a $3$-group, then Corollary~\ref{c:simil_Ma} will complete the proof. 
Let $\pi$ be the projection map onto $H$  and note that the nonidentity elements of $H$ have order $2$, $3$, $7$ or $9$. Every nonidentity element of $H$ lies in a unique maximal abelian subgroup.

For a cyclic subgroup $C\le G$, the image $\pi(C)$ is cyclic and $C\le \pi(C)\times Z$. We claim that: Every maximal cyclic subgroup $C$ of $G$ is of one of two kinds:
\begin{enumerate}
  \item $C=\langle h\rangle\times Z$ with $|h|\in\{2,7\}$ (cyclic of order $18$ or $63$);
  \item $C$ is a $3$-group.
\end{enumerate}
To prove this, let $m=|\pi(C)|\in\set{1,2,3,7,9}$.
\begin{itemize}
  \item $m=1$. Then $C\le Z$. But $Z<\langle h\rangle\times Z\cong C_{63}$ for $h$ of order $7$, so $C$ is not maximal. This case does not occur.
  \item $m\in\{3,9\}$. Then $C\le\pi(C)\times Z$, which is a $3$-group of order at most $81$. So $C$ is a $3$-group.
  \item $m\in\{2,7\}$. Write $\pi(C)=\langle h\rangle$. The group $\langle h\rangle\times Z$ is cyclic, since $\gcd(m,9)=1$, and it contains $C$. By maximality, $C=\langle h\rangle\times Z$.
\end{itemize}
This proves the claim. Now let  $C_1$ and $C_2$ be two distinct maximal cyclic subgroups of $G$.
\begin{itemize}
  \item If at least one of $C_1$, $C_2$ is a $3$-group (the second kind), then $C_1\cap C_2$ is a subgroup of a $3$-group, and hence is a $3$-group.
  \item If both $C_1$, $C_2$ are of the first kind, say $C_i=\langle h_i\rangle\times Z$, then $C_1\ne C_2$ forces $\langle h_1\rangle\ne\langle h_2\rangle$. Now $\langle h_1\rangle, \langle h_2\rangle$ are distinct subgroups of prime order ($2$ or $7$), so $\langle h_1\rangle\cap\langle h_2\rangle=1$. Thus for $(h,z)\in C_1\cap C_2$, we have $h\in\langle h_1\rangle\cap\langle h_2\rangle=1$. Hence $C_1\cap C_2=Z\cong C_9$, a $3$-group.
\end{itemize}
Thus in all cases $C_1\cap C_2$ is a $3$-group and so, by Corollary~\ref{c:simil_Ma}, $\mathcal{E}(G)$ is a cograph.

\smallskip\noindent
{\it Case:  $G=\GL_2^\eps(2^f)$, with $r:=2^f-\eps\in \mathcal{P}^{-\eps}$.}\\
The order of $G$ is $|G|=2^fr^2(2^f+\eps)$ and if we set $Z=Z(G)$ then $Z$ is cyclic of prime order $r$ and $G=Z\times \SL_2^\eps(2^f)\simeq C_r\times \SL_2(2^f)$.
We show that the intersection of  two pairwise  
distinct maximal cyclic subgroups lies in the 
cyclic subgroup $Z$, then by applying Proposition~\ref{p:W} 
(or Corollary~\ref{c:simil_Ma}) we deduce that 
$\mathcal{E}(G)$ is a cograph.
Let $Z=\seq{z}$. Let $C$ be a maximal cyclic  
subgroup  of $G$. Then  either 
\begin{enumerate}
    \item[(i)] $C$ contains $Z$, and so is of the form $C=Z\times D$ for some maximal cyclic subgroup $D$ of $\SL_2^\eps(q)$ having order coprime with $r$; or 
    \item[(ii)] $C$ does not contain $Z$ and $C$ has order divisible by $r$. 
\end{enumerate} 
Note that the missing case (where $C$ is
an $r'$-group and does not contain $Z$) is excluded by maximality, since $C\times Z$ would be a larger cyclic subgroup.
We claim that in case (ii), $C$ has order precisely $r$: let $c$ be a generator of $C$ and write $c=z^ag$, with $a\geq 0$ and $g$ a nontrivial element of $\SL_2^\eps(q)$. Note that  $r$ divides $|g|$, as otherwise $c^{|g|}$ would be a nontrivial power of $z$, whose order is the prime $r$; this fact would imply that $Z\leq C$, which is not the case. Now in $\SL_2^\eps(2^f)$ the elements of order $r=2^f-\eps$ are self-centralising, so $|g|=r$, as any such element generates a maximal cyclic torus of order $r$. Therefore the order of $g$  cannot be larger than $r$, and so also $C$ is cyclic of order $r$ and the claim is proved.

Finally, since $\SL_2^\eps(2^f)=\SL_2(2^f)=\PSL_2(2^f)$ is 
a group where any two distinct maximal cyclic subgroups intersect trivially (see \cite{Dickson}), the intersection of two distinct maximal cyclic subgroups $M_1$ and $M_2$ of $G$ lies in the centre $Z$. Indeed there are 
three sub-cases: both $M_1$ and $M_2$ contain $Z$ (then if $D_i$ denotes the $r'$-part of $M_i$ we have $D_1\neq D_2$ and each $D_i$ is a maximal cyclic subgroup of $\SL_2^\eps(q)$, therefore $D_1\neq D_2$ implies $D_1\cap D_2 = 1$); exactly one of the $M_i$ contains $Z$ (here the other has order
$r$, and the intersection is trivial); neither contains $Z$ (here both have  order $r$ and the intersection is again trivial).
By Corollary~\ref{c:simil_Ma}, we deduce that $\E(G)$ is a cograph.

\smallskip\noindent
{\it Case:  $G=\GL_2^\eps(q)$, with $q=2^t+\eps\in\mathcal{P}^\eps$.}\\
The centre of the group $\GL_2^\eps(q)$ is cyclic of order $q-\eps=2^t$.
We claim that the 
intersection of two pairwise maximal cyclic 
subgroups of $G$ has order a power of two. 
The maximal cyclic subgroups of $G$ having order not a 
$2$-power are of two types: they are either 
\begin{enumerate}
    \item[(i)] centralisers of 
elements of prime order $p$ of the form $Z\times P$, with $P$ a Sylow 
$q$-subgroup of $G$, that is subgroups isomorphic to $C_{2^t}\times 
C_q$; or 
    \item[(ii)] maximal tori, that is, cyclic subgroups 
of order $q^2-1=2^{t+1}(2^{t-1}+\eps)$. 
\end{enumerate}
This follows from 
\cite[Section II, Theorem 7.3]{Huppert} and from~\cite[Chapter 3]{Carter}. Moreover 
a nontrivial element $g$ of odd order dividing $(q + \eps)/2$ is 
non-scalar and lies in a cyclic torus of order $q^2-1$, whose centraliser in $G$ is the whole torus; hence $g$ lies in exactly one maximal torus 
(see also~\cite[Section II, Theorem 7.3]{Huppert} and  
\cite[Chapter 4]{KL}). 
Note that this also holds in the cases $q=3$ when $(q + \eps)/2$ is a $2$-group, for $q=3$ the non-split torus has order $8$, a $2$-group, so there is nothing to prove for it.
This shows that distinct maximal tori meet in subgroups that are $2$-groups. 
The same holds for any two distinct maximal cyclic subgroups of order $2^tq$. The assumptions of Corollary~\ref{c:simil_Ma} are then satisfied, and hence $\mathcal{E}(G)$ is a cograph in this case too. 

\smallskip
We have considered all possibilities, and so have proved that $(d) \Rightarrow (a)$. The proof of part (2) is now complete.

\smallskip
\noindent 
(3)\quad When $q=p$ is a prime of the form $p=3\cdot 2^s+\eps\in 3\mathcal{P}^\eps$ set $\overline{G}=G/N$. Note that in this case $3\mid (p-\eps)$ so $|N|=3$ divides $|Z(G)|$ and $N\cap G'=1$. Thus we can make use of Lemma~\ref{l:central}.
We have 
$$
|\overline{G}|=\frac{1}{3} p(p+\eps)(p-\eps)^2=2^{2s+1}\cdot 3\cdot p\left(\frac{p+\eps}{2}\right)=2^{2s+1}\cdot 3\cdot (3\cdot 2^s+\eps)\cdot(3\cdot 2^{s-1}+\eps)
$$ 
and 
$\overline{Z}=Z(\overline{G})$ has size $2^s$.\\
We prove first that $\mathcal{E}(\overline{G})$ is not a cograph.\\ 
The group $G=\GL_2^\eps(p)$ has three conjugacy classes of maximal abelian subgroups, namely
\begin{itemize}
    \item split tori: isomorphic to $C_{p-\eps}\times C_{p-\eps}=C_{3\cdot 2^s}\times C_{3\cdot 2^s}$,
    \item non-split tori : isomorphic to $C_{p^2-1}$,
    \item Unipotent centralisers: isomorphic to $C_{p(p-\eps)}$.
\end{itemize}
By Lemma~\ref{l:central}, the maximal abelian subgroups of $\overline{G}$ are precisely the quotients of these subgroups modulo $N$; in particular, every maximal cyclic subgroup of $\overline{G}$ lies in one of these projections.
Let $\overline T$ be (the projection modulo $N$ of) a maximal split torus, so that $\overline T$ is isomorphic to $C_{3\cdot 2^s}\times C_{2^s}$ and, to be more precise, let   $\overline  T=\seq{\overline{x}}\times
\seq{\overline{y}}\times 
\seq{\overline{z}},$
where $\overline{x}$ has order 3, $\overline{y}$ has order $2^s$ (and it is not central in $\overline{G}$) and 
$\overline{z}$ is the generator of $\overline{Z}$ and therefore  has order $2^s$. 
Then $A:=\seq{\overline{x},\overline{z}}$ and $B:=\seq{\overline{x},\overline{y}}$ are two distinct maximal cyclic subgroups of $\overline{G}$, both isomorphic to $C_{p-\eps}$. The maximality of $A = \seq{\overline{x}, \overline{z}}$ in $\overline{G}$ comes
from $\Cen_{\overline{G}}(\overline{x}) = \overline T$ (by Lemma~\ref{l:central}, $\overline{x}$ lifts to a non-scalar semisimple element with centraliser a split
torus) and $A$ having order equal to the exponent of $\overline T$. Note that $A\cap B=\seq{\overline{x}}$ has order 3 and  is not in the centre $\overline{Z}$. Let now $C$ be the (projection modulo $N$ of) a unipotent centraliser, so that $C$ is a maximal cyclic subgroup of $\overline{G}$ and its order is $p(p-\eps)/3$. Note that $C$ strictly contains $\overline{Z}$ and therefore  $A\cap C=\overline{Z}$. Thus $A\cap B\not\leq A\cap C$ and $A\cap C\not\leq A\cap B$, and it follows from Proposition~\ref{p:W} that the enhanced power graph $\mathcal{E}(\overline{G})$ is not a cograph. \\

We now prove  that $\mathcal{E}(\overline{G})$ is $C_4$-free.  
Assume to the contrary that $\mathcal{E}(\overline{G})$ contains an induced $C_4$. Then, by Proposition~\ref{p:AB}, there are two distinct non-cyclic subgroups $A$ and $B$ such that $A=\seq{\overline a_1,\overline a_2}$, $B=\seq{\overline b_1,\overline b_2}$, $[A,B]=1$, the orders of $\overline a_i$ and $\overline b_j$ are prime powers and $\gcd(|\overline a_i|,|\overline b_j|)=1$. Note that $|\overline{G}|=2^{2s}\cdot 3\cdot p\cdot(p+\eps)$ and thus $|\overline a_i|$ and $|\overline b_j|$ are: either $2$-powers, or $3$, or $p$, or prime powers (different from 2) dividing $p+\eps$. 
We prove first that $|\overline a_i|$ and $|\overline b_j|$ are coprime to $p$. If this is not the case then, without loss of generality, $|\overline a_1|=p$. Then $\overline a_1$ is a unipotent element and so its centraliser is cyclic of order $2^sp$. 
Hence $B\le\Cen_G(a_1)$ is cyclic, which is a contradiction. Thus none of $|\overline a_i|$, $|\overline b_j|$ is equal to $p$.
Assume now that, say, $|\overline a_1|$ is an odd prime power that divides $p+\eps$. 
Then  $\Cen_{\overline{G}}(\overline a_1)$ is a non-split torus  of order $(p^2-1)/3$, which is a maximal cyclic subgroup of $\overline{G}$. Hence  $B\leq \Cen_{\overline{G}}(\overline a_1)$  is cyclic, a contradiction.

Therefore, without loss of generality, we are reduced to the case $|a_1|=|a_2|=3$ and $b_1,b_2$ of $2$-power order (or vice versa). If $b_1,b_2\in Z(\bar G)$ then $B\le Z(\bar G)$, which is cyclic by Lemma~2.11, a contradiction; so one of them, call it $y$, is non-central. Let $g\in G$ be a lift of $y$ which is a $2$-element (any lift has a power with this property that still maps to $y$). Then $g$ is a non-scalar semisimple element, so $\Cen_G(g)$ is a (split or non-split) torus, and by Lemma~\ref{l:central}, $T:=\Cen_{\bar G}(y)=\Cen_G(g)N/N$ is abelian, with $3$-part of order $3$ (split: $|T|=3\cdot2^{2s}$) or $1$ (non-split: $(p^2-1)/3$). Since $A\le T$ is generated by elements of order $3$ and $T$ is abelian, it follows that $A$ is cyclic of order $\le3$, a contradiction. Thus $\mathcal{E}(\overline{G})$ is $C_4$-free, and part (3) is proved. 
\end{proof}

\subsection{Auxiliary groups.}
\label{subsec:Aux}
\begin{lemma}\label{l:U_3(2)}
If $p$ is a  prime, then the group $\PGL_2(p)$ has enhanced power graph that is $C_4$-free. 
The same holds for the groups  $\PSU_3(2)$ and $\mathrm{PGU}_3(2)$  
\end{lemma}

\begin{proof}
Consider first the case of $G=\PGL_2(p)$, with $p$ a prime. Note that if $p=2$ then $\PGL_2(2)\simeq S_3$ and the result is straightforward. More generally, if $r$ is an odd prime, then the centraliser in $G$ of any nontrivial $r$-element is cyclic. Indeed: for $r = p$ it is
the Sylow $p$-subgroup $C_p$ ; for odd $r | p - 1$ or $r | p + 1$, the element lies in a cyclic
torus of order $p - 1$ or  $p + 1$ respectively, and it is not centralised by anything
outside the torus: in $\PGL_2(p)$ the centraliser of a non-involution in a torus is that torus 
(as the normaliser is dihedral, and elements outside the torus invert the torus) (see also~\cite[Section II, Theorem 7.3]{Huppert}). 
By Corollary~\ref{c:AB}, if $\E(G)$ had an induced $4$-cycle, then there would be two distinct primes $r_1, r_2$ and elements $g_1, g_2\in G$ with $|g_i|=r_i$ such that $\Cen_G(g_i)$ in non-cyclic for each $i$. However, here only $r=2$ can occur. Thus $\mathcal{E}(\overline{G})$ is $C_4$-free.

Now consider the group $G=\PSU_3(2)$ or $G=\PGU_3(2)$. Since  $\PSU_3(2)<\mathrm{PGU}_3(2)$,  by Lemma~\ref{l:mono} it is enough to treat the case  $G=\mathrm{PGU}_3(2)\simeq 
C_3^2:\SL_2(3)$.
We claim that in $G$ there cannot exists subgroups $A$ and $B$ satisfying the conditions of Proposition~\ref{p:AB}(b), and therefore  $\mathcal{E}(G)$ is $C_4$-free. The group $G$ has order $216=2^3\cdot 3^3$. 
We may therefore assume, without loss of generality, that $A$ is generated by $3$-elements and $B$ by $2$-elements. Let $x$ be the involution contained in the cyclic subgroup $\seq{b_1}$. Then 
$A\le \Cen_G(x)\cong\SL_2(3)$.
Indeed, $x$ is the central involution of a complement $H\cong\SL_2(3)$ to $C_3^2$, and $x$ acts as $-1$ on $C_3^2$, so $\Cen_G(x)\cap C_3^2=1$ and $|\Cen_G(x)|\le|G/3^2|=24$. Therefore $\Cen_G(x)=H$.
Now a non-cyclic subgroup of  $\SL_2(3)$ generated by elements of order $3$ coincides with $\SL_2(3)$. Thus $A\simeq\SL_2(3)$. The centraliser in $G$ of this complement $A$ is then  $Z(A)\simeq C_2$ (indeed every element that centralises it also centralises $x$ and therefore  lies in $\Cen_G(x)=A$). We deduce that $B$ is cyclic, and this is a contradiction.
\end{proof}

\subsection{A table of maximal subgroups.}\label{subsec:table}

The following table summarises the maximal subgroups $M$  of $G=\PSL_3^\eps(p)$, where $p$ is a  prime with $p\in\mathcal{P}^\eps\cup3\mathcal{P}^\eps$ as in \eqref{e:p+-}.
A reference for the construction of this  table is 
\cite[Tables 8.3--8.5]{BHRD} (but see also ~\cite[Tables 3.5.A and 3.5.B]{KL}). 
Here $d=\gcd(3,p-\eps)$; $\eps=+1$ in the linear case and $\eps=-1$ in the unitary case. 
The last column of the table synthesises the reason why $\E(M)$ is $C_4$-free.
This information is crucial for the proof of Proposition~\ref{p:PSL_3}, where also the content of this table is explained in detail.

\medskip
\small
\renewcommand{\arraystretch}{1.3}
\begin{longtable}{@{}>{\raggedright\arraybackslash}p{0.9cm}%
>{\raggedright\arraybackslash}p{1.0cm}%
%>{\raggedright\arraybackslash}p{0.7cm}%
>{\raggedright\arraybackslash}p{3.3cm}%
>{\raggedright\arraybackslash}p{5.2cm}@{}}
\toprule
\textbf{Item}
% & \textbf{Class} 
& $\eps$ & \textbf{Structure of $M$} & \textbf{Why $\E(M)$ is $C_4$-free}\\
\midrule
\endfirsthead
\toprule
\textbf{Item} %& \textbf{Class}
& $\eps$ & \textbf{Structure of $M$} & \textbf{Why $\E(M)$ is $C_4$-free}\\
\midrule
\endhead
\bottomrule
\endfoot
 
(a1) %& $\mathcal C_1$
& $+1$ &
$(C_p\times C_p)\tfrac1d\GL_2(p)$ &
Reduction to $\tfrac1d\GL_2(p)$ (Steps 3.1--3.2), then Prop.~\ref{p:GL(2,q)}(2) when $p\in \FF$, (3) when $p\in 3\FF$.\\
 
(a2) %& $\mathcal C_1$
& $-1$ &
$p^{1+2}\rtimes C_{(p^2-1)/d}$ \newline  (Borel) &
Borel-type lemma ($T$ cyclic, $\mathrm C_U(t)\in\{1,Z(U)\}$).\\
 
(a3) %&  $\mathcal C_1$ 
& $-1$ &
$\tfrac1d\GU_2(p)$ &
Prop.~\ref{p:GL(2,q)}(2) if $p\in \MM$, (3) if $p\in 3\MM$.\\
 
(b) %& $\mathcal C_2$
& $\pm1$ &
$(C_{(p-\eps)/d}\times C_{p-\eps}) \rtimes S_3$ &
$d=1$: EPPO, hence a cograph. $d=3$: a commuting pair would force $B$ into a Sylow $3$-subgroup $C_3^2$, impossible.\\
 
(c) %& $\mathcal C_3$ 
& $\pm1$ &
$C_{(p^2+\eps p+1)/d} \rtimes C_3$ &
Frobenius group with cyclic kernel and complement: Thm.~\ref{p:partition} \\
 
(d) % & $\mathcal C_6$ 
& $\pm1$ &
$\PSU_3(2)$, $\PGU_3(2)\cong 3^2 \rtimes \SL_2(3)$ &
Lemma~3.4, and $\PSU_3(2)\le\PGU_3(2)$.\\
 
(e) %& $\mathcal C_8$ 
& $\pm1$ &
$\PGL_2(p)$ &
Lemma~3.4 (Cor.~\ref{c:AB}: all odd-prime centralisers are cyclic).\\
 
(f) %& $\mathcal S$ 
& $\pm1$ &
$\PSL_3(2)$, $A_6$; \newline for $\eps=-1$, $p=5$: $A_7$, $M_{10}$ &
$\PSL_3(2)$, $A_6\in \mathcal{L}_1$ (cographs);\qquad $A_7$ by \cite[Thm.~B]{BFP}; $M_{10}\le M_{11}$ and $M_{11}$ by \cite[Thm.~B]{BFP}.\\
\end{longtable}

\subsection{Proof of Proposition~\ref{p:PSL_3}.}
\label{subsec:Prop_PSL3}

\begin{prop}\label{p:PSL_3}
The enhanced power graphs of the simple groups $\PSL_3(q)$ and $\PSU_3(q)$, $q\geq 3$, are $C_4$-free if and only if, respectively, $q\in\set{4}\cup \mathcal{F}\cup 3\mathcal{F}$ and $q\in\mathcal{M}\cup 3\mathcal{M}$.
\end{prop}

\begin{proof}
Let 
$q=p^f$, with $p$ a prime and $f\geq 1$. We use the notation previously introduced: 
namely we set $G=\PSL_3^\eps(q)$ and 
recall  that, for $\eps=1$ this means $G=\PSL_3(q)$ while for $\eps=-1$ this means $G=\PSU_3(q)$). 
Note that the group  $\PSL_3(4)$
is an EPPO group  and therefore, by Lemma~\ref{l:eppo}, its enhanced power graph is a cograph and thus $C_4$-free. 
We may therefore assume that $q\neq 4$ when $\eps=1$ and $q\geq 3$ when $\eps=-1$.

 Also, set $\mathcal{P}^\eps$ and $3\mathcal{P}^\eps$ to be respectively $\mathcal{F}$ and $3\mathcal{F}$, when $\eps =1$, and $\mathcal{M}$ and $3\mathcal{M}$, when $\eps=-1$, as in \eqref{e:p+-}. Moreover, let $\mathbb{K}$ be the underlying field, so $\mathbb{K}=\mathbb{F}_q$ when $\eps=1$ and 
$\mathbb{K}=\mathbb{F}_{q^2}$ when $\eps=-1$. Also let $w$ be an element of multiplicative order $q-\eps$ in $\mathbb{K}^*$ (that is: $w$ is respectively a generator for the multiplicative group $\mathbb{F}_q^*$, when $\eps=1$, and a  generator for the cyclic subgroup of order $q+1$ of $\mathbb{F}_{q^2}^*$, when $\eps=-1$). Let  $W=\seq{w}\simeq C_{q-\eps}$. Set also
$d=\gcd(3,q-\eps)$. The proof proceeds in a series of steps.

\noindent
In Steps 1 and 2, and in item (a2) of Step 3, we  use the anti-diagonal Hermitian form 
$$
J=\begin{pmatrix}
0 & 0 & 1\\
0 & 1 & 0\\
1 & 0 & 0
\end{pmatrix}
$$ 
to define the unitary groups, while 
in item~(b) of Step~3 we use $I_3$. Our choices of the matrices defining the form are made for convenience; two different Hermitian matrices with the same degree and signature  define  isomorphic unitary groups.

\smallskip\noindent 
\emph{Step 1.\quad If $q$ is not a prime then $\mathcal{E}(G)$ is not $C_4$-free.}

Let $\alpha_1$ and $\alpha_2$ be two nonzero elements of $\mathbb{K}$ that are independent over the prime subfield $\mathbb{F}_p$  of $\mathbb{K}$, and such that $\mathrm{tr}(\alpha_i)=\alpha_i+\alpha_i^q=0$ in the unitary case (note that in this case 
the $\mathbb{F}_p$-subspace 
$\set{\alpha\in\mathbb F_{q^2}:\alpha+\alpha^q=0}$ has dimension $f\geq 2$). Consider the following elements of 
$\SL_3^\eps(q)$
$$a_1=\begin{pmatrix}
1 & 0 & \alpha_1\\
0 & 1 & 0\\
0 & 0 & 1
\end{pmatrix}
\quad \textrm{and} \quad  
a_2=\begin{pmatrix}
1 & 0 & \alpha_2\\
0 & 1 & 0\\
0 & 0 & 1
\end{pmatrix}.$$ 
They lie in the centre of the Sylow $p$-subgroup of $\SL_3^\eps(q)$ that consists of upper unitriangular matrices. Let 
 $\overline{a_1}$ and $\overline{a_2}$ be the projections 
in $\PSL_3^\eps(q)$ respectively of $a_1$ and $a_2$.  Then $|\overline{a_i}|=p$ and, since $q\neq p$ and $\alpha_1$ is not a multiple of $\alpha_2$, if we  set $A:=\seq{\overline{a_1},\overline{a_2}}$, then $A$ is an elementary abelian subgroup of  $G$ of order $p^2$. 
Since $q\neq 4$ if $\eps=1$ and $q\neq 2$ if $\eps=-1$,
Corollary~\ref{c:Catalan} shows  that $q-\eps$ is not a power of $3$, unless $G=\PSU_3(8)$. Hence, if $G\neq \PSU_3(8)$,  there is  a prime $r\neq 3$ dividing  $q-\eps$. In this situation, let $\lambda$ be an element of $\mathbb{K}^*$ of order $r$ and let 
$$
b_1=\begin{pmatrix}
\lambda & 0 & 0\\
0 & \lambda^{-2} & 0\\
0 & 0 & \lambda
\end{pmatrix}
$$
and set $\overline{b_1}$ to be its projection in $G$. Otherwise if $G=\PSU_3(8)$ let $\overline{b_1}$ be 
the image of $\mathrm{diag}(\lambda,\lambda^{-2},\lambda)$ where now $\lambda$ has order $9$ in $\mathbb{F}_{64}^*$. In both cases,  $\overline{b_1}$ is a nontrivial element of $G$ of order $r$ (or $3$).  In particular, $\gcd(|\overline{b_1}|,|\overline{a_i}|)=1$. Note also that $b_1$ centralises both $a_1$ and $a_2$, and therefore $\overline{b_1}$ centralises the subgroup $A$. 
Now, let $c\in \SL^\eps_3(q)$ be defined as follows:
$$
c=\begin{pmatrix}
1 & x& y\\
0 & 1 & -x^q\\
0 & 0 & 1
\end{pmatrix}
$$
where if $\eps=1$ then $(x,y)=(x,0)$, for any fixed  $x\in\mathbb{K}^*$; and if $\eps=-1$ then  $(x,y)\in\mathbb{K}^2$ is such that  $x\neq 0$ and $y+y^q+x^{q+1}=0$. Then $c$ is a nontrivial element of $\SL_3^\eps(q)$. Note that $c$ commutes with $a_1$ and $a_2$. As usual, let 
$\overline{c}$ be the projection of $c$ in  $G$ and let 
$$
\overline{b_2}=\overline{c}^{-1}
\overline{b_1}\overline{c}.
$$  
Then $[\overline{b_2},\overline{a_i}]=1$ and $|\overline{b_2}|=|\overline{b_1}|$. Note that $\overline{b_2}$ is the projection in $\PSL_3^\eps(q)$ of the element 
$$\begin{pmatrix} 
\lambda & x(\lambda - \lambda^{-2}) & -x^{q+1}(\lambda - \lambda^{-2}) \\ 
0 & \lambda^{-2} & x^q(\lambda - \lambda^{-2}) \\ 
0 & 0 & \lambda 
\end{pmatrix}$$ 
and, since $|\lambda|\neq 3$, this shows that 
$\overline{b_2}\not\in\seq{\overline{b_1}}$. Thus if we set $B=\seq{\overline{b_1},\overline{b_2}}$, then the subgroup $H=AB$ satisfies the conditions of Proposition~\ref{p:AB}(b) and this implies that $\mathcal{E}(G)$ is not $C_4$-free.

\smallskip
Thus Step 1 is proved, and so from now on we assume that $q=p$ is a prime. In particular $q$ is odd and $q\geq3$.

\smallskip\noindent
\emph{Step 2.\quad If $p\not\in \mathcal{P}^\eps\cup 3\mathcal{P}^\eps$ then $\mathcal{E}(G)$ is not $C_4$-free.}

The group $G$ contains maximal split tori  $T$ isomorphic to $C_{(p-\eps)/d}\times C_{p-\eps}$, where $d=\gcd(3,p-\eps)$. Now if $p\not\in\mathcal{P}^\eps\cup3\mathcal{P}^\eps$, we claim that 
there are two distinct primes that divide $(p-\eps)/d$. 
For, since $p$ is odd, $2\mid p-\eps$, and as $d\in\{1,3\}$, $2\mid(p-\eps)/d$. If $(p-\eps)/d$ had only one prime divisor we would have $(p-\eps)/d=2^b$ for some $b\geq1$, as $p$ is odd. For $d=1$ this gives $p=2^b+\eps\in \PP^\eps$; for $d=3$ it gives $p=3\cdot2^b+\eps$,  so $p\in3\PP^\eps$. This contradicts the assumptions in Step 2, and hence we have $t$ and $u$, two different prime divisors of $(p-\eps)/d$. Then  $T$  contains an abelian subgroup isomorphic to $
C_t^ 2\times C_u^2$. By Corollary~\ref{c:AB_application}, $\mathcal{E}(T)$, and so also
$\mathcal{E}(G)$,  is not $C_4$-free.

\smallskip
Thus the claim in Step 2 is proved, and so from now we assume that $q=p\in \mathcal{P}^\eps\cup 3\mathcal{P}^\eps$. By Corollary~\ref{c:C_4_on_maximal}, $\mathcal{E}(G)$  is 
$C_4$-free if and only if $\mathcal{E}(M)$ is $C_4$-free for every maximal subgroup $M$  of $G$. So our next step is to examine all such subgroups.

\smallskip\noindent
\emph{Step 3.\quad  $\mathcal{E}(M)$  is 
$C_4$-free for every  maximal subgroup $M$ of $G$.}

According to
\cite[Tables 8.3--8.5]{BHRD}   or ~\cite[Tables 3.5.A and 3.5.B]{KL},
%\cite[Theorem 6.5.3]{GLS3} 
all maximal subgroups $M$ of $G$ appear in the following list:
\begin{enumerate}
\item[(a)] the image in $\PSL_3^\eps(p)$ of a stabiliser in $\SL_3^\eps(q)$ of a proper subspace of the natural module $V$; more precisely: either a maximal parabolic subgroup of $G$, or, when $\eps=-1$, the image in $G$ of the stabiliser of a proper non-degenerate subspace of $V$;
\item[(b)] an extension of an abelian group of type $C_{\frac{p-\eps}{d}}\times C_{p-\eps}$ by $S_3$, the image in $G$ of the stabiliser in $\SL_3^\eps(p)$  of a decomposition of $V$ as a direct (orthogonal if $\eps=-1$) sum of three $1$-dimensional subspaces;
\item[(c)] Frobenius groups of type $C_{(p^2+\eps p+1)/d}\rtimes C_3$;
\item[(d)] $\PSU_3(2)$  and (if it occurs) $\mathrm{PGU}_3(2)\cong 3^2 \rtimes  \SL_2(3)$;
\item[(e)] $\PGL_2(p)$;
\item[(f)]  $\PSL_3(2)$, $A_6$; or $\eps=-1$,  $p=5$ and  $M=A_7$ or $M_{10}$. 
% \item[(f)]  $\PSL_3(2)$, $A_6$, $A_7$ (only for $\eps=-1$ and $p=5$) and $M_{10}$ (only for $\eps=-1$ and $p=5$). 
\end{enumerate}

\smallskip\noindent
\emph{Cases (c)-(f):\quad  
Using our results, we show that  $\E(M)$ is $C_4$-free for these subgroups $M$.} 

For case (c), we claim that 
$\gcd(3,(p^2+\eps p+1)/d)=1$. 
For $d=1$: if $p\equiv-\eps\pmod3$ then $p^2+\eps p+1\equiv1$, and $p=3$ gives $13$ or $7$. For $d=3$: $p\equiv\eps\pmod3$ gives $p^2+\eps p+1\equiv3\pmod9$.  The group $M$ here is a Frobenius group  with cyclic Frobenius kernel of order $n=(p^2+\eps p+1)/d$. A generator of the complement $C_3$ acts on the kernel by $x\mapsto x^{\eps p}$, and this map has order $3$ on the kernel since $p^3-\eps=(p-\eps)(p^2+\eps p+1)$ and it is fixed-point-free. Thus $M$ satisfies part (a) of  Theorem~\ref{p:partition}, and  it follows from this result that $\E(M)$ is a cograph, and hence is $C_4$-free. For  
case (d), we use the fact that $\PSU_3(2)<\mathrm{PGU}_3(2)$ and  Lemma~\ref{l:U_3(2)} to coclude that $\E(M)$ is $C_4$-free.
For case (e), we have that $\mathcal{E}(\PGL_2(p))$ is  $C_4$-free by Lemma~\ref{l:U_3(2)}. 
For the groups $M$ in case (f), we see that $\E(M)$ is $C_4$-free for $M=A_7, M_{11}$ by the first inclusion of \eqref{eq:class_S},  and then we apply  Lemma~\ref{l:mono} for the other groups, since $A_6<A_7$ and $M_{10} < M_{11}$.

\smallskip\noindent
\emph{Case (b):\quad  We show $\E(M)$ is $C_4$-free by disproving the conditions of Proposition~\ref{p:AB}$(b)$.} 

Let $V$ be the natural module of dimension $3$ over $\mathbb{K}$  on which $\SL_3^\eps(p)$ acts and let respectively $\seq{e_1}\oplus\seq{e_2}\oplus\seq{e_3}$ be a direct  decomposition of $V$ if $\eps =1$ and 
$\seq{e_1}\perp\seq{e_2}\perp\seq{e_3}$ be an
orthogonal decomposition of $V$ when $\eps=-1$ (thus in particular in this case we are using the identity matrix $I_3$ to define the unitary group). 
Let $M$ be the projection modulo the centre of the stabiliser in $\SL_3^\eps(p)$ of this decomposition. We claim that $\mathcal{E}(M)$ is always $C_4$-free, under the assumptions on $q=p\in \mathcal{P}^\eps\cup 3\mathcal{P}^\eps$, and our strategy to prove this consists in showing that $M$ does not admit a subgroup $H=AB$ satisfying the conditions of Proposition~\ref{p:AB}$(b)$. \\
We have that 
$M=D\rtimes S$ where 
$$D=\set{\begin{bmatrix}
    a& 0 &0 \\
    0 & b& 0\\
    0 & 0& (ab)^{-1}
\end{bmatrix}: a,b \in W}\simeq C_{\frac{p-\eps}{d}}\times C_{p-\eps}$$
and 
$$S=\seq{x=\begin{bmatrix}
    0 & 0 & 1 \\
    1 & 0 & 0\\
    0 & 1 & 0
\end{bmatrix},
y=\begin{bmatrix}
    0 & -1 & 0 \\
    -1 & 0 & 0\\
    0 & 0 & -1
\end{bmatrix}}\cong S_3.$$
Note that 
$|x|=3$,  $|y|=2$ and an easy computation shows that 
$$
\Cen_M(x)=\begin{cases}\seq{x}\cong C_3 & \textrm{if } p\in\mathcal{P}^\eps\\
\seq{x}\times \seq{\rho}\simeq C_3\times C_3 &  \textrm{if } p\in 3\mathcal{P}^\eps
\end{cases}\quad \mbox{where}\quad 
\rho=\begin{bmatrix}
    1 & 0 &0 \\
    0 & w_1 & 0\\
    0 & 0 & w_1^{2}
\end{bmatrix}
$$ and $w_1=w^{(p-\eps)/3}$ is the generator for the unique subgroup of order $3$ in $\mathbb{K}^*$. 
If $p\in \mathcal{P}^\eps$, then $d=1$, $p=2^t+\eps\geq3$, and $M\simeq C_{2^t}\times C_{2^t}\rtimes S_3$  
is an EPPO group, since elements of order three are self-centralising
(elements of $D$ are $2$-elements; an element projecting to an involution of $S_3$ squares into $D$, hence is a $2$-element; an element projecting to a $3$-cycle satisfies $g^3=\det(d)I=I$, so has order~$3$). Therefore, by Lemma~\ref{l:eppo},  $\E(M)$ is a cograph and hence is $C_4$-free. 
Let now $p=3\cdot 2^s+\eps\in 3\mathcal{P}^\eps$. Then $d=3$ and 
$M\cong (C_{2^s}\times C_{2^s}\times C_3)\rtimes S_3$.
Assume, for a contradiction, that there exist subgroups $A=\seq{a_1,a_2}$ and $B=\seq{b_1,b_2}$ as in Proposition~\ref{p:AB}$(b)$. Since the prime-power elements of $M$ have orders either a power of $2$  or a power of  $3$, we may assume that  $|a_1|=|a_2|=3$ and $|b_1|, |b_2|$ are $2$-powers.
We may assume also that $a_1\not\in D$ (as $|\overline D|_3=3)$, and hence   $a_1=d_0x'$ with $d_0\in\overline D$ and $x'\in S_3$ of order $3$. Since $\overline D$ is abelian, $a_1$ and $x'$ induce the same action on $\overline D$, so $\Cen_{\overline D}(a_1)=\Cen_{\overline D}(x)=\langle\rho\rangle$ of order $3$. As $M/\overline D\cong S_3$, $|\Cen_M(a_1)|\le3\cdot|\Cen_{\overline D}(a_1)|=9$; and $\langle a_1,\rho\rangle$ has order $9$. Hence $\Cen_M(a_1)=\langle a_1,\rho\rangle$ is a Sylow $3$-subgroup, but then $B\leq \Cen_M(a_1)$ is a $3$-group, which is a contradiction since $B$ is generated by nontrivial $2$-power-order elements. Thus $\E(M)$ is $C_4$-free for subgroups $M$ in case (b).

\smallskip\noindent
\emph{Case (a):\quad Finally we show $\E(M)$ is $C_4$-free for all $M$ in Aschbacher's class $\mathcal{C}_1$.} 

The subgroups $M$ in case (a) are maximal subgroups belonging to Aschbacher's class $\mathcal{C}_1$, and the isomorphism type of $M$ depends on the value of $\eps=\pm 1$.

\noindent
For $\eps=1$, there is a unique isomorphism type of maximal subgroups in class $\mathcal{C}_1$:
\begin{enumerate}
    \item[(a1)] 
$M$ is the projection of the stabiliser of a $1$-subspace of $V$ and 
$$M\simeq (C_p\times C_p) \rtimes \tfrac1d\GL_2(p),$$
here $\frac{1}{d}\GL_2^\eps(p)$ denotes the quotient group of $\GL_2^\eps(p)$ modulo its central subgroup of order $d=\gcd(3,p-\eps)$.
\end{enumerate}
For $\eps=-1$, there are two different types of maximal subgroups in class $\mathcal{C}_1$:
\begin{enumerate}
\item[(a2)] projections of stabilisers of totally isotropic $1$-subspaces of $V$, namely the Borel subgroups of $G$, isomorphic to
$$
M\simeq p^3\rtimes C_{(p^2-1)/d},
$$
\item[(a3)] projections of  stabilisers of non-degenerate $1$-subspaces of $V$  isomorphic to
$$
M\simeq \tfrac1d\GU_2(p).
$$
\end{enumerate}
We first treat  the unitary case, namely $\eps=-1$, so $M$ is a subgroup of $\PSU_3(p)$.

\smallskip\noindent
\emph{Subcase (a2):\quad We show that $\E(M)$ is $C_4$-free  using Proposition~\ref{p:AB} for all $M$ of type (a2).}

Up to conjugation a maximal subgroup $M$ of type (a2) is the projection, modulo the centre,  of the Borel subgroup $U\rtimes  T$  of $\SU_3(p)$, where  
$$
U=\set{\begin{pmatrix}
    1 & x & y \\
    0 & 1 & -x^p\\
    0 & 0 & 1
\end{pmatrix}: x, y\in \mathbb{K}, x^{p+1}+y+y^p=0}
$$
is a Sylow $p$-subgroup of $\SU_3(p)$ of order $p^3$, and $T$ is a cyclic torus of order $p^2-1$, namely  
$$
T=\left\{t(k):=\mathrm{diag}(k,k^{p-1},k^{-p}):
k\in\mathbb{K}^{*}\right\}.
$$
 (For this representation we refer the reader to~\cite[Chapter II, Theorem 10.12]{Huppert}.)
In particular $M\simeq \overline{U}\rtimes \overline T$ with $\overline U\simeq U$ and $\overline{T}\simeq C_{(p^2-1)/d}$. 
Note that $Z(\overline U)$ is cyclic of order $p$. We prove that 
for every nontrivial element $\overline t\in\overline T$ its centraliser $\Cen{\overline U}(\overline t)\in \set{1,Z(\overline U)}$. 
Let $\overline{T}_1$ be the image of 
$T_1=\set{t(k):k^{p+1}=1}$, a cyclic group of $T$ of order $(p+1)/d$.
Now, the diagonal matrix $t(k)$ acts on $Z(U)$ as multiplication by $k^{p+1}$ and on $U/Z(U)\cong K$ as multiplication by $k^{2-p}$. Note that $k^{p^2-1}=1$ since $k\in\mathbb{K}^{*}=\mathbb{F}_{p^2}^{*}$.
If $k^{2-p}=1$ then, since $p^2-1=(p^2-4)+3\equiv 3\pmod{p-2}$, we have $k^3=1$ and hence $k=k^{p-1}=k^{-p}$ so that $t(k)$ is the scalar $kI_3$, and hence is trivial in $\overline T$. 
% (for $k\neq1$: $k^p=k^2$ forces $p\equiv2\pmod3$, whence $t(k)=kI_3$). 
So for $1\ne t\in \overline T$ no nonzero element of $U/Z(U)$ is fixed, which gives $\Cen_U(t)\le Z(U)$, and $\Cen_U(t)=Z(U)$ if and only if $k^{p+1}=1$, that is, if and only if $t\in \overline{T}_1$.  
Since commutators lie in $U$ and $U\cap Z(\SU_3(p))=1$, the above argument shows that  for a nonidentity $p'$-element $\overline t\in \overline T$
$$\Cen_{\overline U}(\overline t)=\begin{cases} 1 & \textrm{ if } \overline t\in \overline T\setminus \overline  T_1\\ Z(\overline  U)\simeq C_p & \textrm{ if } \overline  t\in \overline T_1. \end{cases}$$
All the assumptions of Lemma~\ref{l:borel} (applied to $\overline{U}\rtimes \overline{T}$) are therefore  satisfied and we deduce that  $\mathcal{E}(M)$ is $C_4$-free for every $M$ of type (a2).

\smallskip\noindent
\emph{Subcase (a3):\quad We show that $\E(M)$ is $C_4$-free  using Proposition~\ref{p:AB} for all $M$ of type (a3).}

Note that in this case a subgroup $M=\GU_2(p)/N$ with $|N|=d$  is a central quotient of $\GU_2(p)$ by a central cyclic subgroup of order $d$. Therefore  by Proposition~\ref{p:GL(2,q)} (part (2) if $d=1$, and part (3) if $d=3$)
we conclude that $\mathcal{E}(M)$ is $C_4$-free.

Finally, we consider the case $\eps=1$, so $G=\PSL_3(p)$ and $M$ is of type (a1). For this case we prove first the following intermediate result (which will allow us to apply Corollary~\ref{c:C_4_on_maximal}). 

\smallskip\noindent
\emph{Subcase (a1):\quad We show  that $\E(M)$ is $C_4$-free   if and only if $\E(\tfrac1d\GL_2(p))$ is 
$C_4$-free.}

Recall that here $p\in \mathcal{P}^+\cup3\mathcal{P}^+ = \mathcal{F}\cup3\mathcal{F}$, so for $d=\gcd(3, p-1)$, either $d=1$ and $p=2^e+1\in \mathcal{F}$ or $d=3$ and $p=3\cdot2^e+1\in 3\mathcal{F}$, for some $e\geq1$. A maximal subgroup  
$M$ of type (a1) is the projection in $\PSL_3(p)$ of 
$$
\set{\begin{pmatrix}
    \delta^{-1} & x_1 &x_2 \\
    0 & a & b\\
    0 & c & d
\end{pmatrix}: x_1, x_2, a, b, c, d \in \mathbb{F}_p, \delta=ad-bc\neq 0}\simeq (C_p\times C_p)\rtimes \GL_2(p).
$$
In particular we can write $M=V\rtimes  T$
where $V$ is the image modulo scalars of the following subgroup of $\SL_3(p)$: $$\widetilde{V}:=\set{ \begin{pmatrix}
    1 & x_1 &x_2 \\
    0 & 1 & 0\\
    0 & 0 & 1
\end{pmatrix}: x_1, x_2 \in \mathbb{F}_p} $$
and $T$ the image of 
$$
\widetilde{T}:=\set{\begin{pmatrix}
    \delta^{-1} & 0 &0 \\
    0 & a & b\\
    0 & c & d
\end{pmatrix}: a, b, c, d \in \mathbb{F}_p, 
\delta=ad-bc\neq 0} \simeq \GL_2(p).
$$
In particular $V$ is  elementary abelian of order $p^2$ and $T$ is isomorphic to  $\tfrac1d\GL_2(p)$. 
Moreover, since $\widetilde{T}$ acts on $\widetilde{V}$ with kernel the scalar subgroup of order $d$, $T$ acts on $V$ faithfully and transitively on $V\setminus\set{1}$. We also have that 
$V$ self-centralising in $M$.
We show that $\E(M)$ is $C_4$-free if and only if $\E(\tfrac1d\GL_2(p))$ is so. 
One implication is trivial  by Lemma~\ref{l:mono} since  $T<M$ (and $T\simeq \tfrac1d\GL_2(p)$).
Conversely, we assume now that $\mathcal{E}(T)$ is $C_4$-free and by contradiction that $\mathcal{E}(M)$ is not. We  let $H=AB$ be a subgroup of $M$ satisfying the conditions of Proposition~\ref{p:AB}. We complete the proof via a series of claims.

\smallskip\noindent
\emph{Subcase (a1) - Claim 1:\quad $V\not\leq A$  and $V\not\leq B$.}

Assume that this is not the case. Then, without loss of generality $V\leq A$. Since $B\leq \Cen_M(A)$ this implies that $B$ centralises $V$. Now, the action of $T$ on $V$ is faithful  and $V$ is self-centralising in $M$. As a consequence we have   $B\leq \Cen_M(V)=V$, and since $B$ is non-cyclic this implies that $B=V$. 
Also $A\leq \Cen_M(B)=\Cen_M(V)=V$, and since $|V|=p^2$, this means that both $A$ and $B$ are $p$-groups,  which contradicts condition (b)(iii) of Proposition~\ref{p:AB}. Thus Claim 1 is proved.

\smallskip\noindent
\emph{Subcase (a1) - Claim 2:\quad $A\cap V=B\cap V=1$.}

Assume to the contrary that, say, $A\cap V\neq 1$. Then by Claim 1. $A\cap V$ is cyclic of order $p$ and since $T$ acts transitively on the nontrivial elements of $V$ we may assume that 
$A\cap V=\seq{v}$  where 
$$
v=\begin{bmatrix}
    1 & 0 &1 \\
    0 & 1 & 0\\
    0 & 0 & 1
\end{bmatrix}
$$ 
generates the centre of the Sylow $p$-subgroup $P$  consisting of unipotent upper triangular matrices. Then since $B$ centralises $A$ and $v\in A$ we have $B\leq \Cen_M(v)$. Also  
$$
\Cen_M(v)=P\rtimes \seq{\delta},\quad \mbox{where}\quad \delta= \mathrm{diag}(w,w^{-2},w)\ \mbox{with $w$ a generator of $\mathbb{F}_p^*$.} 
$$
Indeed, the centraliser has order $p^3(p-1)/d$ since $T$ is transitive on $V\setminus\{1\}$, and $P\langle\delta\rangle$ has precisely that order and centralises $v$.
Recall that  $|\delta|=(p-1)/d=2^e\geq 2$.
Since $B\leq \Cen_M(A)\leq \Cen_M(v)$ and $|\Cen_M(v)|=2^e\cdot p^3$
where $2^e=(p-1)/d$,
the only prime numbers that can divide the orders of $b_1,b_2\in B$ are $2$ and $p$. 

Assume first that one of the $b_j$,  say  $b_1$, is a $2$-element. Then $|a_i|$ is odd (for $i=1,2$) and $b_1\in B$ is conjugate in $\Cen_M(v)$ to some element of $\seq{\delta}$. Thus for some $x\in P$, $x^{-1}b_1x\in\seq{\delta}$. Since $[x,v]=1$ we may replace $A$ and $B$ by $A^x$ and $B^x$  respectively, and hence assume that 
$b_1=\mathrm{diag}(\lambda,\lambda^{-2},\lambda) \in\seq{\delta}$, for some $\lambda$. Now 
$A\leq \Cen_M(B)$ and therefore $A$  lies in  
\begin{equation}\label{e:claim2}
    \Cen_M(b_1)\leq 
\set{\begin{bmatrix}
    (ab)^{-1} & 0 &x \\
    0 & a & 0\\
    0 & 0 & b
\end{bmatrix}: x\in \mathbb{F}_p, a,b\in \mathbb{F}_p^*} =\seq{v}\rtimes D,
\end{equation}
a subgroup isomorphic to $C_p\rtimes (C_{(p-1)/d}\times C_{(p-1)})$.  Suppose first that $p\in \mathcal{F}$.
Since $\gcd(|a_i|,2)=1$, we must have  
$|a_1|=|a_2|=p$, but then $A$ coincides with the unique Sylow $p$-subgroup $\seq{v}$ of $\Cen_M(b_1)$, which contradicts the fact that $A$ is non-cyclic. Thus $p\in 3\mathcal{F}$ with  $p=3\cdot 2^e+1$ and $d=3$, and  $|\Cen_M(b_1)|$
is divisible by three primes: $2, 3$  and $p$. Moreover, $\Cen_M(b_1)$ has a normal Sylow $p$-subgroup, $\seq{v}$, which is cyclic of order $p$. 
Now, $A\leq \Cen_M(B)\leq \Cen_M(b_1)\leq\seq{v}\rtimes D$ as in \eqref{e:claim2}, and an element of $M$ commuting with $b_1=\mathrm{diag}[\lambda,\lambda^{-2},\lambda]$ must preserve the eigenspaces of $b_1$, namely $\langle e_1,e_3\rangle$ and $\langle e_2\rangle$, 
% giving the displayed block form 
(note that for $d=3$ the elements $b_1$ and $\omega b_1$ have different eigenvalue multisets, so no projective fusion occurs). Moreover, as $A$ is not cyclic, at least one generator of $A$, say $a_2$, is not a $p$-element, so  $|a_2|=3$. As $D$ is a Hall $p'$-subgroup of $\langle v\rangle\rtimes D$, the element $a_2=(\rho')^z$ with $\rho'\in D$ of order $3$ and $z\in\langle v\rangle$. Replacing $(A,B)$ by $(A^{z^{-1}},B)$ (noting that $z$ centralises $B$ and $v\in A^{z^{-1}}$) we may assume that $a_2=\rho'\in D$. Since $D$ has a unique subgroup of order $3$, $\langle a_2\rangle=\langle\rho\rangle$, and $\Cen_M(\rho)=D$ 
(as $M$ fixes $\langle e_1\rangle$, and an element of $M$ conjugating $\rho$ to $\omega\rho$ would send the $1$-eigenvector $e_1$ to an $\omega^{-1}$-eigenvector, forcing $\omega=1$). 
Hence $B\le\Cen_M(v)\cap\Cen_M(\rho)=(P\rtimes\langle\delta\rangle)\cap D=\langle\delta\rangle$, so $B$ is cyclic, which is a contradiction.

Thus neither $b_1$ nor $b_2$ is a $2$-element, and since we showed that 
the only primes that can divide  $|b_1|, |b_2|$ are $2$ and $p$, both $b_1$ and $b_2$ must be $p$-elements. Further, they both lie in the unique Sylow $p$-subgroup $P$ of $\Cen_M(v)$. Since $B=\seq{b_1,b_2}$  is not cyclic, we have that either $B=P$ or $B$ has index $p$ in $P$. In either case $B\trianglelefteq P$ and therefore $\seq{v}=Z(P)< B$. Thus we are in the situation where $\seq{v}\leq A\cap B$, and since $A$ and $B$ centralise each other, 
$$
AB\leq \Cen_M(v)=P\rtimes \seq{\delta}.
$$  
Since the $b_j$ are $p$-elements, the $a_i$ must be $2$-elements  that are 
$P$-conjugate
to elements of $\seq{\delta}$. Finally note that the centraliser in $P$ of any nontrivial element $(\delta')^y\in\seq{\delta}$, with $1\neq\delta'\in\langle\delta\rangle$ and $y\in P$, lies in $\langle v\rangle$ (indeed, $\delta'=\mathrm{diag}(\lambda,\lambda^{-2},\lambda)$ acts on $P/Z(P)$ as multiplication by $\lambda^{\pm3}\neq1$). This implies that $\Cen_P(a_1)$ is either trivial or  has order $p$. In either case $\Cen_P(a_1)$ cannot contain $B$, and we have a contradiction. Thus Claim 2 is proved.

\smallskip

By Claims 1 and 2 above we have the following:  
\begin{itemize}
\item $A\simeq AV/V$ and $B\simeq BV/V$,
\item $[AV/V,BV/V]=1$,
\item $\gcd(|a_iV|,|b_jV|)=1$ for all $i,j$.
\end{itemize}
Therefore the group $M/V$, which is isomorphic to $T\simeq \tfrac1d\GL_2(p)$, contains two non-cyclic subgroups $AV/V$ and $BV/V$ satisfying the conditions of Proposition~\ref{p:AB}(b). We have therefore proved that 
$\mathcal{E}(M)$ is $C_4$-free if and only if $\mathcal{E}(\tfrac1d\GL_2(p))$ is $C_4$-free. That is to say, we have completed proving the assertion in Subcase (a1).

\smallskip
The fact that $\mathcal{E}(\tfrac1d\GL_2(p))$ is $C_4$-free is proved in Proposition~\ref{p:GL(2,q)} (part (2) if $p\in\mathcal{P}^\eps$ and part (3) if $p\in3\mathcal{P}^\eps$). Thus $\mathcal{E}(M)$ is $C_4$-free for all maximal subgroups of type (a1).

\smallskip
This therefore completes the proof of Step 3, that 
$\mathcal{E}(M)$ is $C_4$-free for every maximal subgroup $M$ of $G$. 
Finally, by Corollary~\ref{c:C_4_on_maximal} we conclude that $\mathcal{E}(G)$ is $C_4$-free. Thus the proof of Proposition~\ref{p:PSL_3} is complete. 
\end{proof}

\section{Ree groups and the Tits group}
\label{sec:Ree_Tits}

\begin{prop}\label{p:Ree}
The enhanced power graphs of the Ree groups $\null^2G_2(q)$, with $q=3^n$ and $n=2m+1>1$, are not $C_4$-free. 
\end{prop}

\begin{proof}
Let $G=\null^2G_2(q)$ with $q=3^n$ and $n=2m+1>1$. 
% and prove that  $\mathcal{E}(G)$ is not $C_4$-free. 
Our basic reference for these groups is~\cite{het}. 
If $P$ denotes a Sylow $3$-subgroup of $G$, the following facts  come from~\cite[Theorem 2.1$(b),(h)$]{het}.

\begin{enumerate}
    \item\label{1} $|P|=q^3$ and $N_G(P)=P\rtimes W$ with $W\cong C_{q-1}.$ The derived group $P'$ of $P$ is elementary abelian of order $q^2$ and contains the centre $Z(P)$ which is elementary abelian of order $q.$
    \item\label{2} If $\sigma$ is the involution in $W$,  then $\Cen_P(\sigma)=\Cen_{P'}(\sigma)$ is elementary abelian of order $q$ and $\Cen_P(\sigma)\cap Z(P)=1.$
\end{enumerate}
We fix the Sylow $3$-subgroup $P$ and we let $\sigma$ be the involution in $W$, where $N_G(P)=P\rtimes W$ as above. Choose
$$
 1\ne z\in Z(P),\qquad \sigma^z\ne\sigma.
 $$
This is possible because $\Cen_P(\sigma)\cap Z(P)=1$. Also since $\Cen_P(\sigma)$ has rank at least $2$ over the prime field, we may choose independent elements $b_1,b_2$ in $\Cen_P(\sigma)$, and we recall that $\Cen_P(\sigma)\subseteq P'$.
Since $P'$ is abelian and contains $z,b_1,b_2$, both $\sigma$ and $\sigma^z$ centralise both  $b_1$ and $b_2$. Hence the tuple
\[
 (\sigma,b_1,\sigma^z,b_2,\sigma)
\]
is an induced $C_4$ since: two distinct involutions $\sigma, \sigma^z$ do not generate a cyclic group, and $\langle b_1,b_2\rangle\cong C_3^2$ is noncyclic; also the edges exist because the corresponding pairs consist of commuting elements of coprime orders.
\end{proof}

\begin{prop}\label{p:Tits}
The enhanced power graph of the Tits group $\null^2F_4(2)'$ is  $C_4$-free. 
\end{prop}
\begin{proof}
 In~\cite[p. 74]{Atlas} the  maximal subgroups of 
$G=\null^2F_4(2)'$  are 
described. See also ~\cite{Wilson}.\\
Assume to the contrary that $\mathcal{E}(G)$ is not $C_4$-free. Hence by Proposition~\ref{p:AB} there exist distinct subgroups $A=\seq{a_1,a_2}$ and $B=\seq{b_1,b_2}$ satisfying the conditions of Proposition~\ref{p:AB}(b). 
From~\cite[p. 75]{Atlas} we see that, for a prime $p$, 
the $p$-elements of $G$  with centraliser not a $p$-group are those in the following conjugacy classes:  $2A, 2B, 3A, 4A$ and $5A$.
Moreover the order of the centraliser of 
an element in one of these classes is respectively: $10{,}240=2^{11}\cdot 5$, $1{,}536=2^9\cdot 3$, $108=2^2\cdot 3^3$, $192=2^6\cdot 3$ and $50=2\cdot 5^2$.\\
Let $S_A$ (resp.\ $S_B$) be the set of primes dividing $|a_1|,|a_2|$ (resp.\ $|b_1|,|b_2|$); these must be disjoint non-empty subsets of $\{2,3,5\}$. If $x\in\{a_i,b_j\}$, all elements of the other subgroup lie in $\Cen_G(x)$, so their prime orders divide $|\Cen_G(x)|$:
\begin{center}
\small
\begin{tabular}{@{}lll@{}}
\toprule
class of $x$ & $|\Cen_G(x)|$ & primes available to `the other side'\\
\midrule
$2A$ & $2^{11}\cdot5$ & $\{5\}$\\
$2B$ & $2^{9}\cdot3$ & $\{3\}$\\
$4A$ & $2^{6}\cdot3$ & $\{3\}$\\
$3A$ & $2^{2}\cdot3^3$ & $\{2\}$\\
$5A$ & $2\cdot5^2$ & $\{2\}$\\
\bottomrule
\end{tabular}
\end{center}
Since $\gcd(|a_i|,|b_j|)=1$, at least one of the possibilities for $x$ has order $3$ or $5$, and by the table, the only prime distinct from $|x|$ dividing $|\Cen_G(x)|$ is $2$. Thus, interchanging $A$ and $B$ if necessary, we may assume that $A$ is generated by $2$-elements and $S_B\subseteq\{3,5\}$. If $S_B=\{3,5\}$, say $b_1\in3A$ and $b_2\in5A$, then $A\le\Cen_G(b_1)\cap\Cen_G(b_2)$, which has order dividing $\gcd(108,50)=2$, so $A$ is cyclic, a contradiction. Hence $S_B=\{5\}$ or $S_B=\{3\}$. 
If $S_B=\{5\}$, then by the table,
$a_1,a_2\in2A$; while if $S_B=\{3\}$, then by the table 
$a_1,a_2\in2B\cup4A$. 
Therefore,  we have  just two different situations to consider: either
\begin{enumerate}
\item $a_1,a_2\in 2A$ and $b_1,b_2\in 5A$; or 
\item $a_1,a_2\in 2B\cup 4A$ and $b_1,b_2\in 3A$. 
\end{enumerate}
In particular, $A$ is generated by $2$-elements and $B$ by elements of order $r$, where $r=3$ or $5$. 
The maximal local subgroups described in \cite{Wilson} give the following structure for the centralisers
$$ \Cen_G(b_1)\cong
 \begin{cases}
 3_+^{1+2}\rtimes C_4,&r=3,\\
 C_5\times D_{10},&r=5,
 \end{cases}$$
(where $D_{10}$ denotes the dihedral group of order $10$).
In particular, note that the Sylow $r$-subgroup of $\Cen_G(b_1)$ is a normal subgroup and the corresponding quotient is cyclic. Since $A$ is noncyclic and the Sylow $2$-subgroups of these centralisers are cyclic, the generators $a_1,a_2$ do not commute. Therefore
the nontrivial element
$$x=[a_1,a_2] $$
belongs to the normal Sylow $r$-subgroup and has order $r$.

Since $x\in A$ we have $B\le \Cen_G(x)$. Every element of order $r$ in this centraliser belongs to its normal Sylow $r$-subgroup, so $B$ is also contained in the Sylow $r$-subgroup of $\Cen_G(x)$. Since $B$ is noncyclic,
\[
 r^2\mid |B|.
\]
However, an involution $t\in A$ centralises $B$, and we have
$$
 |\Cen_G(t)|\in\{2^{11}\cdot5,\;2^9\cdot3\}.
$$
Neither of these orders is divisible by $9$ or $25$, and so we have a contradiction. So no suitable subgroups $A, B$ exist, and we conclude that  $\mathcal{E}(G)$ is $C_4$-free.
\end{proof}

\section{Proof of Theorem~\ref{t:main} 
}
In this section we complete the proof of Theorem~\ref{t:main}. 

\begin{proof}[Proof of Theorem~\ref{t:main}] 

\noindent
\emph{Sufficiency.} 
By \cite[Theorem B]{BFP}, groups in the list  $\mathcal{L}_1$ in \eqref{e:L1} have enhanced power graphs that  are cographs, and hence are $C_4$-free by Theorem~\ref{t:ThmA}. Also, for $G\in\{A_7,M_{11},J_1\}$, $\mathcal{E}(G)$ is $C_4$-free by \cite[Theorem~B]{BFP}. Next for $G=\PSL_3(q)$ with $q\in \FF\cup3\FF$, or $G=\PSU_3(q)$ with $q\in \MM\cup3\MM$, $\mathcal{E}(G)$ is $C_4$-free by Proposition~\ref{p:PSL_3}; and for $G={}^2F_4(2)'$, $\mathcal{E}(G)$ is $C_4$-free by Proposition~\ref{p:Tits}.

\noindent
\emph{Necessity.} 
Let $G$ be a nonabelian simple 
group such that $\E(G)$ is $C_4$-free, and such that $G$ is not 
in the list $\mathcal{L}_1$. By \cite[Theorem B]{BFP}, one of the following holds: 
$G\in\{A_7,M_{11},J_1,{}^2F_4(2)'\}$, or 
$G$ is $\PSL_3(p)$ ($p$ an odd prime), $\PSU_3(q)$ ($q>2$), or $\mathrm{Ree}(q)$ ($q=3^{2m+1}>3$). The Ree groups are excluded by Proposition~\ref{p:Ree}, while Proposition~\ref{p:PSL_3} forces $p\in \FF\cup3\FF$ or $q\in \MM\cup3\MM$, for $G=\PSL_3(p)$ or $G=\PSL_3(q)$, respectively.
\end{proof}

\begin{remark}
{\rm Our proofs consist of a theoretical analysis. Nevertheless, for confirmation, we double-checked the small cases with computations using the computer algebra system GAP~\cite{GAP}. In particular, we 
listed the maximal subgroups of the groups  $\PSL_3(q)$ with $q\in\{3,5,7,13\}$ and $\PSU_3(q)$ with $q\in\{3,5,7,11\}$ and compared the lists  with items (a)--(f) of Step~3 of Proposition~\ref{p:PSL_3}. Then the $C_4$-freeness itself (via Proposition~\ref{p:AB}) was tested on each maximal subgroup. We also
verified that $\E(G)$ is not $C_4$-free for the remaining groups $\PSL_3(q)$ with $q\le13$, $q\notin\{2,4\}$, and $\PSU_3(q)$ with $3\le q\le13$.
For the case of the Tits group, the class names, the centraliser orders $10{,}240$, $1{,}536$, $108$, $192$, $50$, and the structure of $\Cen_G(3A)$ and of $\Cen_G(5A)$ used in Proposition~\ref{p:Tits} were checked with  AtlasRep~\cite{Atlasrep}.    }
\end{remark}

		\vspace{10mm}
\noindent {\Large{\bf Conflict of interest}}
\vspace{2mm}

\noindent Declarations of conflict of interest in the manuscript: none.


\begin{thebibliography}{99} 

\bibitem{Aalipour}
G.~Aalipour, S.~Akbari, P.~J.~Cameron, R.~Nikandish, F.~Shaveisi,
\emph{On the structure of the power graph and the enhanced power graph of a group},
Electron.\ J.\ Combin.\ \textbf{24} (2017), no.~3, Paper 3.16.

\bibitem{BHRD}
J.~N. Bray, D.~F. Holt, and C.~M. Roney-Dougal,
\newblock {\em The Maximal Subgroups of the Low-Dimensional Finite Classical Groups},
  London Mathematical Society Lecture Note Series, vol.~407.
\newblock Cambridge University Press, Cambridge, 2013.


\bibitem{BFP}
D.~Bubboloni, F.~Fumagalli, C.~E.~Praeger,
\emph{Enhanced power graphs of finite groups with cograph structure}, J. London Math. Soc. (to appear), DOI: 10.1112/jlms.70773.

\bibitem{Carter}
R. W. Carter, \emph{Simple Groups of Lie Type}, Wiley Classics Library, John Wiley \& Sons, 1989.
			
\bibitem{Atlas}
J. H. Conway, R. T. Curtis, S. P. Norton, R. A. Parker, R. A. Wilson, ATLAS of finite groups. Maximal subgroups and ordinary characters for simple groups. With computational assistance from J. G. Thackray. 
 Oxford University Press, Eynsham, 1985.
                


\bibitem{Dickson}
L.E.~Dickson, 
\emph{Linear groups, with an exposition of the Galois field theory}, 
Dover Publ., New York, 1958.


\bibitem{GAP}
The GAP~Group, \emph{GAP -- Groups, Algorithms, and Programming},
Version 4.13.1, 2024, \url{https://www.gap-system.org}.

\bibitem{GLS3} D.~Gorenstein, R.~Lyons, R.~Solomon, \emph{The classification of the finite simple groups. Number 3. Part I. Chapter A. Almost simple K-groups}, Mathematical Surveys and Monographs, 40.3. American Mathematical Society, Providence, RI, 1998.

\bibitem{Guy2004}
R.~K. Guy,
\emph{Unsolved Problems in Number Theory},
3rd ed.,
Problem Books in Mathematics,
Springer, New York, 2004.

\bibitem{het} L. Héthelyi,
 E. Horv\'ath, 
F. Petényi, \emph{The depth of the maximal subgroups of Ree groups}, Communications in Algebra, {\bf 47}(1) (2019), 37–66. https://doi.org/10.1080/00927872.2018.1461885 

%\bibitem{Humphreys} J.~E. Humphreys, \emph{Linear Algebraic Groups}, Graduate Texts in Mathematics, vol.~21, Springer-Verlag, New York, 1998.
	


\bibitem{Huppert}
B.~Huppert,
\emph{Finite Groups I},
Grundlehren der mathematischen Wissenschaften, Volume 364,
Springer, Cham, 2025.


\bibitem{KL}
P. B. Kleidman, M. W. Liebeck, \emph{The Subgroup Structure of the Finite Classical Groups}, London Mathematical Society Lecture Note Series, Vol. 129, Cambridge University Press, 1990.




\bibitem{Miha}
Mihăilescu, Preda (2004), \emph{Primary Cyclotomic Units and a Proof of Catalan's Conjecture}, J. Reine Angew. Math., 2004 (572): 167--195.


    
\bibitem{Wilson}
R. A.~Wilson \emph{The geometry and maximal subgroups of the simple groups of A.~Rudvalis and J.~Tits}, Proc. London Math. Soc. (3) {\bf 48} (1984), no. 3, 533--563.

\bibitem{Atlasrep}
R.~A. Wilson, R.~A. Parker, S.~Nickerson, J.~N. Bray, T.~Breuer,
\emph{AtlasRep, A GAP Interface to the Atlas of Group Representations},
Version 2.1.9, 2024,
{\url{https://www.math.rwth-aachen.de/~Thomas.Breuer/atlasrep}}.

\end{thebibliography}
\end{document}